\documentclass[11pt,a4paper]{article}
\usepackage[margin=1in]{geometry}
\usepackage{amsmath,amssymb,amsthm}
\usepackage{tikz}
\usepackage[hidelinks]{hyperref}
\hypersetup{
 pdftitle={The last log-concavity inequality for independence sequences of trees with perfect matchings},
 pdfauthor={Heshun Fan},
 pdfkeywords={independence sequence, log-concavity, perfect matching, tree},
 pdfdisplaydoctitle=true
}
\newtheorem{theorem}{Theorem}[section]
\newtheorem{proposition}[theorem]{Proposition}
\newtheorem{lemma}[theorem]{Lemma}
\theoremstyle{definition}
\newtheorem{definition}[theorem]{Definition}
\numberwithin{equation}{section}
\newcommand{\cF}{\mathcal F}
\newcommand{\cB}{\mathcal B}
\newcommand{\join}{\mathbin{\sqcup}}
\newcommand{\rt}{\mathcal R}
\newcommand{\dn}[1]{\left\lfloor #1\right\rfloor_{\!*}}
\newcommand{\up}[1]{\left\lceil #1\right\rceil_{\!*}}
\newcommand{\arxiv}[1]{\href{https://arxiv.org/abs/#1}{\nolinkurl{arXiv:#1}}}
\title{The last log-concavity inequality for independence sequences of trees with perfect matchings}
\author{Heshun Fan\\
{\small School of Mathematics and Statistics}\\
{\small Huazhong University of Science and Technology, Wuhan 430074, China}\\
{\small \href{mailto:U202410055@hust.edu.cn}{U202410055@hust.edu.cn}}}
\date{}
\begin{document}
\maketitle

\begin{abstract}
Let $a_j$ count the independent sets of size $j$ in a tree with a
perfect matching of size $m\ge2$. The largest independent sets have size $m$.
We prove that the least order of such a tree for which
$a_{m-1}^2<a_{m-2}a_m$ is 66. In fact, the reverse inequality is strict
for every such tree on 4 to 64 vertices. We give a tree on 66 vertices
and count its independent sets of the three largest sizes by conditioning on one matching
edge. For the lower bound, we contract the matching and root the resulting
tree at a centroid. This reduces the computation to pairs of forests
whose components have at most 16 matching edges each. We use interval arithmetic
to bound the difference $a_{m-1}^2-a_{m-2}a_m$ after dividing by
$a_m^2$ and verify the finite calculation in Lean.
\end{abstract}

\section{Introduction}\label{sec:intro}
For a tree $T$, write $a_j=a_j(T)$ for the number of independent
sets of $j$ vertices, including $a_0=1$, and let $\alpha=\alpha(T)$ be
the largest size of such a set. The independence polynomial is
$I_T(y)=\sum_{j=0}^{\alpha}a_jy^j$. Its coefficient sequence is
log-concave if $a_j^2\ge a_{j-1}a_{j+1}$ for $1\le j<\alpha$.
We ask how small a tree with a perfect matching can be if this inequality
fails at $j=\alpha-1$.

A perfect matching of size $m$ gives $\alpha\le m$, since an independent
set meets each matching edge at most once. Each colour class of the
bipartite tree contains one endpoint of every matching edge, so
$\alpha=m$. The inequality at $j=m-1$ therefore involves independent sets
that miss at most two matching edges.
\begin{theorem}\label{thm:main}
Let $T$ be a tree with a perfect matching of size $m\ge 2$.
If $m\le 32$, then
\[
 a_{m-1}(T)^2>a_{m-2}(T)a_m(T).
\]
There is a tree with a perfect matching of size $33$ for which
$a_{32}^2<a_{31}a_{33}$. Thus the minimum order for failure at the
penultimate index among trees with a perfect matching is $66$.
\end{theorem}

The two
26-vertex trees in Kadrawi and Levit~\cite[Fig.~1]{KL} have
$\alpha=14$ and fail at index $13$. Neither admits a perfect matching.
Bautista-Ramos, Guill\'en-Galv\'an and G\'omez-Salgado~\cite[Definition~1 and Corollary~4]{BGG}
give trees of order $19s+6$ that fail at the penultimate index
$10s+2$ for $s\ge9$. Their independence number $10s+3$ also
exceeds half the order.

For even order $2m$, the case $\beta=1$ of a conjecture of Ramos
and Sun~\cite[Conjecture~4.2]{RS} would force $\alpha\ge m+2$
whenever log-concavity fails at index $m-1$.
In earlier work~\cite[Theorems~1.2 and~1.3]{Fan} we constructed trees
with perfect matchings for which log-concavity fails at any prescribed
positive distance below $\alpha$, or at several odd distances in the
same tree. Section~5 of~\cite{Fan} gives an example on 90 vertices
for distance one. The lower bound in Theorem~\ref{thm:main} requires
checking every tree with a perfect matching of size $2\le m\le32$.

\paragraph{Organization.}
In Section~\ref{sec:example} we compute the last three coefficients
of the 66-vertex tree. Section~\ref{sec:forests} shows how to obtain
these counts for smaller trees with perfect matchings from two forests at a
central matching edge. The number of possible forests makes it useful
to test many of them at once. Section~\ref{sec:coordinates} derives
a formula for the gap $a_{m-1}^2-a_{m-2}a_m$ suited to this purpose.
Section~\ref{sec:check} proves the bounds used in the finite check
and completes the proof.

\paragraph{Conventions and notation.}
All graphs are finite, simple and undirected. The order of a graph
is its number of vertices. We call the two endpoints of an edge
in a fixed perfect matching a \emph{pair}. A pair is empty for an
independent set if neither endpoint belongs to the set. We use $x$
to count empty pairs. Thus for a tree with $m$ pairs the polynomial
that counts independent sets by empty pairs is
\begin{equation}\label{eq:holes}
 \Phi_T(x)=\sum_{j=0}^m a_{m-j}(T)x^j=x^m I_T(1/x).
\end{equation}

\section{A tree on 66 vertices}\label{sec:example}
In our example most maximum independent sets choose one endpoint
of the central pair, but most sets two below maximum choose the other. Start with the path
\[
 V_A,U_A,V_B,U_B,V_C,U_D,V_D,U_E,V_E
\]
in this order and add the edge $V_CU_C$. Attach nine paths of
length two at each of $V_A,V_E$, three at each of $U_B,U_D$,
and four at $U_C$. Each path starts at the specified vertex and
adds two new vertices. Denote the resulting tree by $T_*$. The
five edges $U_iV_i$ for $i\in\{A,B,C,D,E\}$ and the outer edges of
the $28$ new paths form a perfect matching.
\begin{figure}[ht]
\centering
\begin{tikzpicture}[x=1.33cm,y=1cm,font=\small]
\definecolor{ink}{RGB}{19,72,107}
\tikzset{pair/.style={draw=ink,line width=1.9pt},edge/.style={draw=black,line width=.65pt},
dot/.style={circle,fill=black,inner sep=1.7pt}}
\foreach \i in {0,2,5,7} \draw[pair] (\i,0)--(\i+1,0);
\foreach \i in {1,3,4,6} \draw[edge] (\i,0)--(\i+1,0);
\draw[pair] (4,0)--(4,1.12);
\foreach \i/\lab in {0/V_A,1/U_A,2/V_B,3/U_B,4/V_C,5/U_D,6/V_D,7/U_E,8/V_E}
  \node[dot,label=below:$\lab$] at (\i,0) {};
\node[dot,label=right:$U_C$] at (4,1.12) {};
\foreach \i/\j/\k in {0/0/9,3/0/3,4/1.12/4,5/0/3,8/0/9}{
  \begin{scope}[shift={(\i,\j)}]
  \draw[edge] (0,0)--(0,.55);
  \draw[pair] (0,.55)--(0,1.1);
  \node[dot] at (0,.55) {};
  \node[dot] at (0,1.1) {};
  \node[anchor=west,inner sep=2pt] at (0,.83) {$\times\k$};
  \end{scope}}
\end{tikzpicture}
\caption{The tree $T_*$. Thick edges form the matching. Each mark
$\times k$ represents $k$ copies of the indicated two-edge path
with only the starting vertex in common.}\label{fig:example}
\end{figure}
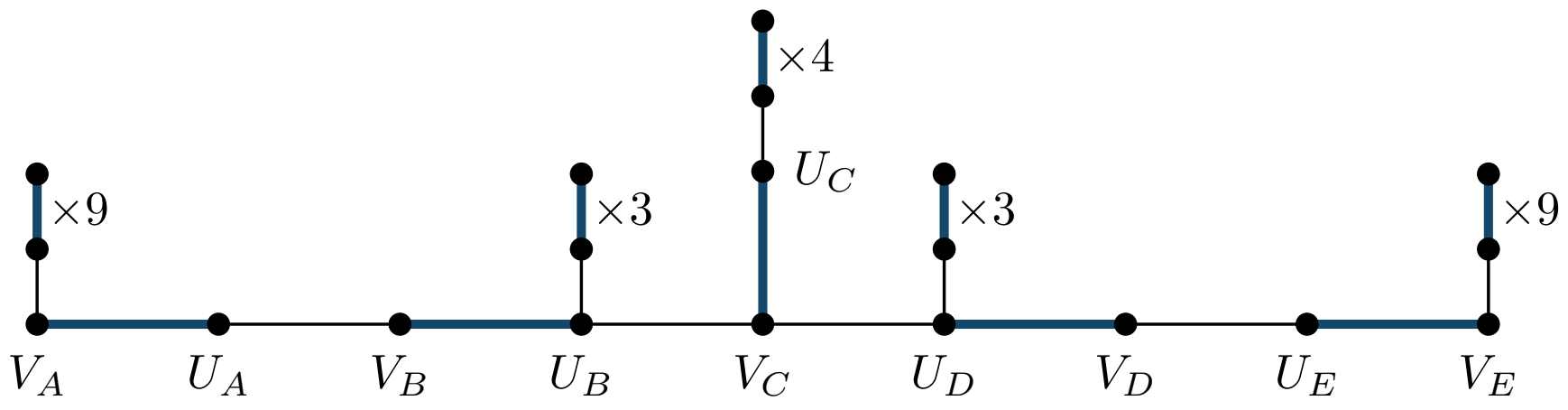

Consider the pair of new vertices on an attached path in
Figure~\ref{fig:example}. If the starting vertex is absent, either
new vertex may be chosen, or the pair may be empty. If the starting
vertex is present, only the far vertex may be chosen, or the pair may
be empty. The respective factors in~\eqref{eq:holes} are
\[
 P=2+x,\qquad P_0=1+x.
\]
On the pair $U_A V_A$ and its nine paths, let $W$ count all choices
and $W_0$ those with $U_A$ forbidden. Selecting $U_A$, selecting
$V_A$ and leaving the pair empty contribute $P^9,P_0^9,xP^9$,
respectively. Hence
\[
 W=P_0P^9+P_0^9,\qquad W_0=P_0^9+xP^9.
\]

Delete the edge $U_BV_C$. For the component containing $U_BV_B$,
let $H$ count all choices and $H_0$ those with $U_B$ forbidden.
Selecting $V_B$ forbids $U_A$, whereas leaving the pair empty
places no restriction on $U_A$. Selecting $U_B$ restricts its three
attached paths. Consequently
\begin{equation}\label{eq:arm}
 H_0=P^3(W_0+xW)=P^3(P_0^{10}+xP^{10}),\qquad H=P_0^3W+H_0 .
\end{equation}
By symmetry, the component attached to $V_C$ through $U_D$
has the same polynomials $H,H_0$, now with $U_D$ forbidden in $H_0$.
For the central pair $U_CV_C$, selecting
$U_C$ restricts its four paths. Selecting $V_C$ forbids both
$U_B$ and $U_D$. Leaving the pair empty imposes no restriction.
We obtain
\begin{equation}\label{eq:example}
 \Phi_{T_*}(x)=P_0^4H^2+P^4H_0^2+xP^4H^2 .
\end{equation}

Modulo $x^3$, \eqref{eq:arm} gives
$H_0=8+8\,284x+53\,734x^2$ and
$H=521+12\,648x+70\,696x^2$.
The three terms of~\eqref{eq:example} give the following counts.
\begin{center}
\begin{tabular}{lrrr}
\hline
Choice on $U_CV_C$ & $a_{33}$ & $a_{32}$ & $a_{31}$\\
\hline
$U_C$ & $271\,441$ & $14\,264\,980$ & $287\,982\,646$\\
$V_C$ & $1\,024$ & $2\,122\,752$ & $1\,115\,993\,344$\\
Empty & $0$ & $4\,343\,056$ & $219\,553\,568$\\
\hline
Total & $272\,465$ & $20\,730\,788$ & $1\,623\,529\,558$\\
\hline
\end{tabular}
\end{center}
Fewer than one in 250 maximum independent sets contains $V_C$,
yet more than two thirds of the sets of size $31$ contain it.
The totals give
\begin{equation}\label{eq:failure}
 a_{31}a_{33}-a_{32}^2=12\,589\,409\,919\,526>0 .
\end{equation}

\section{Enumeration at a central matching edge}\label{sec:forests}
Deleting $U_C,V_C$ in Figure~\ref{fig:example} leaves four
components attached to $U_C$ and two attached to $V_C$.
Choosing an endpoint forbids one vertex in each component attached
to it. Thus each endpoint has a forest with two counts, one
unrestricted and one forbidding all these vertices. To enumerate
smaller trees we first choose a matching edge that keeps the
components small.

\begin{lemma}\label{lem:centre}
In a tree with a perfect matching of size $m$ there is a matching
edge whose two endpoints can be deleted so that every remaining
component has a perfect matching of size at most $\lfloor m/2\rfloor$.
\end{lemma}
\begin{proof}
Contract each matching edge to a vertex. The resulting graph is a tree
on $m$ vertices, since a cycle or parallel edges after contraction
would give a cycle before contraction. Start at any vertex of this
tree. If a component of its deletion has more than $m/2$ vertices,
move to the neighbour in that component. The component now lying
behind us has fewer than $m/2$ vertices. Any component still too
large is strictly smaller than the one we entered. The process
therefore stops at a centroid. Its deletion corresponds to deleting
the endpoints of one matching edge in the original tree. All other
matching edges remain intact.
\end{proof}

Each remaining component attaches by exactly one edge to one of
the two deleted vertices. We must remember which vertex of the
component meets that edge.
\begin{definition}\label{def:branch}
A \emph{branch} is a tree with a perfect matching and a distinguished
vertex, called its attachment vertex. Its root pair consists of that
vertex and its mate, in that order. In a forest of branches each
component has its own attachment vertex. We measure the size of a
branch or forest by its number of pairs.
\end{definition}

Write $F$ for the polynomial counting independent sets of a forest by
empty pairs, and $G$ for the polynomial with all its attachment
vertices forbidden. The empty forest has $(F,G)=(1,1)$. Call $v=(F,G)$ the record of the forest. For disjoint
forests with records $v_i=(F_i,G_i)$, $i=1,2$, their union has record
\begin{equation}\label{eq:join}
 v_1\join v_2=(F_1F_2,G_1G_2).
\end{equation}
To form a branch, take a new ordered pair $L,R$ joined by an edge.
Join $L$ to each attachment vertex of the first forest and $R$ to
each attachment vertex of the second. Mark $L$ as the new attachment
vertex. The resulting record is
\begin{equation}\label{eq:root}
 \rt(v_1,v_2)=(F',G'),\qquad
 \begin{aligned}
 F'&=G_1F_2+F_1G_2+xF_1F_2,\\
 G'&=       F_1G_2+xF_1F_2.
 \end{aligned}
\end{equation}
Indeed, the summands of $F'$ correspond to choosing $L$, choosing
$R$, and choosing neither. Forbidding $L$ removes the first summand.
Only $F'$ is needed at the centroid.

All calculations from now on take place modulo $x^3$. Both
\eqref{eq:join} and~\eqref{eq:root} preserve congruences modulo $x^3$,
so discarding higher coefficients at any stage leaves the three
required counts unchanged. For example, a single pair gives
$(2+x,1+x)$, and taking this record
and $(1,1)$ as inputs to~\eqref{eq:root} gives the four-vertex
path with $F'=3+4x+x^2$.

Let $\cB_s$ be the set of records of branches of size $s$ and
$\cF_{n,c}$ the set of records of forests of size $n$ whose
components have size at most $c$. Apply $\join$ and $\rt$ to sets
by taking all pairs of inputs, using disjoint copies of the
underlying forests. We have $\cF_{0,c}=\{(1,1)\}$,
$\cF_{n,0}=\varnothing$ for $n>0$, and
$\cF_{n,c}=\cF_{n,n}$ for $c>n$.
\begin{lemma}\label{lem:enum}
For $s\ge1$ and $1\le c\le n$ the records satisfy
\begin{align}
 \cB_s&=\bigcup_{i=0}^{s-1}
    \rt(\cF_{i,i},\cF_{s-1-i,s-1-i}),\label{eq:branches}\\
 \cF_{n,c}&=\cF_{n,c-1}\ \cup\
    (\cB_c\join\cF_{n-c,c}).\label{eq:forests}
\end{align}
For a tree $T$ with $m$ pairs, put $c=\lfloor m/2\rfloor$.
Then $\Phi_T\bmod x^3$ occurs as the first polynomial of a record in
\begin{equation}\label{eq:centroid}
 \bigcup_{j=0}^{\lfloor(m-1)/2\rfloor}
    \rt(\cF_{j,c},\cF_{m-1-j,c}).
\end{equation}
\end{lemma}
\begin{proof}
Deleting the root pair of a branch leaves two forests, distinguished
by the endpoint to which their components were joined. Mark the
vertex of each component that was adjacent to that endpoint.
Reattaching the components by~\eqref{eq:root} recovers the branch.
Conversely, adding the root pair to any such two forests produces a
tree and extends their matching by one edge. This proves
\eqref{eq:branches}. Both orders of the forests matter because $G'$
forbids the first endpoint.

A forest counted in~\eqref{eq:forests} either has no component of
size $c$ or splits off one such component. The cap on the remainder
is still $c$, so equal components may occur with any multiplicity.
Every union on the right has the required size and cap.
Finally choose the pair in Lemma~\ref{lem:centre}. The two sides
have total size $m-1$. Interchanging them leaves $F'$ unchanged
in~\eqref{eq:root}, so the smaller side may come first
in~\eqref{eq:centroid}.
\end{proof}

For $m\le32$ it suffices to build $\cB_s$ through $s=16$ and
$\cF_{n,c}$ through $n=31$, $c\le\min(n,16)$. At size $n$,
compute $\cB_n$ first when $n\le16$, then the forest sets in
increasing order of $c$. Equation~\eqref{eq:branches} uses only
smaller forests.

To see the scale of a direct enumeration, let $b_s$ count
branches of size $s$ up to isomorphism preserving the matching
and the attachment vertex. Each endpoint of the root pair carries an
unordered multiset of branches. The endpoints are distinguished, so
\[
 \sum_{s\ge1}b_s y^s=y\prod_{s\ge1}(1-y^s)^{-2b_s}.
\]
The coefficient of $y^s$ on the right depends only on earlier
coefficients. Expansion gives $b_1=1$, $b_2=2$, $b_3=7$ and
$b_{16}=3\,466\,799\,104$. Many branches can be treated together
if we bound the difference of the two sides of the log-concavity
inequality directly.

\section{A formula for the last log-concavity gap}\label{sec:coordinates}
For a record $v=(F,G)$ write
\[
 F=A+Bx+Cx^2,\qquad G=X+Yx+Zx^2 .
\]
Here $A\ge X>0$. In each component one can choose the colour class
that avoids the attachment vertex and still meet every pair.
At the final root we need the sign of $B^2-AC$. For a single
record the two terms share the scale $A^2$. Taking a minimum of $B$
and maxima of $A,C$ across different records loses this cancellation.
We therefore divide the gap by $A^2$. To simplify products we multiply both
$F/A$ and $G/X$ by the polynomial $1-rx+r^2x^2/2$, where $r=B/A$.
This cancels the linear term of $F/A$ and changes the linear
coefficient of $G/X$ from $Y/X$ to $Y/X-r$.

\begin{definition}\label{def:coords}
For each record put
\begin{equation}\label{eq:coords}
 \rho=\frac AX,\quad r=\frac BA,\quad u=\frac YX,\quad d=u-r,
 \qquad \ell=r^2-\frac{2C}{A},\quad z=2ur-r^2-\frac{2Z}{X}.
\end{equation}
\end{definition}
The sign test now follows from
\begin{equation}\label{eq:sign}
 \frac{2(B^2-AC)}{A^2}=r^2+\ell .
\end{equation}
For $E(s)=1-sx+s^2x^2/2$ we have $E(s)E(t)=E(s+t)$ modulo
$x^3$. Direct multiplication gives
\begin{equation}\label{eq:centre}
 E(r)F/A=1-\ell x^2/2,\qquad
 E(r)G/X=1+dx-zx^2/2 .
\end{equation}
Thus in~\eqref{eq:join}, $\rho$ multiplies and $r,u,d,\ell$
add. Multiplying the factors $E(r_i)G_i/X_i$ in~\eqref{eq:centre}
gives the cross term $d_1d_2x^2$, so
\begin{equation}\label{eq:joinz}
 z(v_1\join v_2)=z_1+z_2-2d_1d_2 .
\end{equation}

At a new root, the two choices of endpoint have weights proportional
to $X_1A_2$ and $A_1X_2$ among sets with no empty pairs. Write
\begin{equation}\label{eq:mean}
 p=\frac{\rho_2}{\rho_1+\rho_2},\qquad
 h=\frac{\rho_1\rho_2}{\rho_1+\rho_2},\qquad
 M(f,g)=pf+(1-p)g .
\end{equation}
In particular $p$ is the fraction choosing the first endpoint.
Let $A'$ and $X'$ be the constant terms of $F'$ and $G'$ in
\eqref{eq:root}. An empty root pair contributes
$h=A_1A_2/(X_1A_2+A_1X_2)$ to the linear coefficient of $F'/A'$.
Write $Q(f,g)=h+M(f,g)$. In Lemma~\ref{lem:root}, $t$ and $w$ are the
linear coefficients of $E(r_1+r_2)F'/A'$ and $E(r_1+r_2)G'/X'$,
respectively, and $-L/2$ is the quadratic coefficient of $E(r_1+r_2)F'/A'$.
\begin{lemma}\label{lem:root}
For the record $\rt(v_1,v_2)$ of~\eqref{eq:root} let primes denote
the new coordinates and put
\[
 t=Q(d_1,d_2),\quad w=d_2+\rho_2,\quad
 L=M(z_1+\ell_2,\ell_1+z_2).
\]
Then
\begin{align}
 r'&=r_1+r_2+t=Q(u_1+r_2,r_1+u_2),&
 \ell'&=t^2+L,\label{eq:full}\\
 \rho'&=1+\rho_2/\rho_1,&
 u'&=r_1+u_2+\rho_2,\label{eq:restricted}\\
 d'&=w-t=M(w-d_1,0),&
 z'&=\ell_1+z_2+t^2+2td'.\label{eq:diff}
\end{align}
Equivalently, $z'=\ell_1+z_2+w^2-(d')^2$.
\end{lemma}
\begin{proof}
The constant terms in~\eqref{eq:root} give
$A'=X_1A_2+A_1X_2$ and $X'=A_1X_2$. Hence
$X_1A_2/A'=p$, $A_1X_2/A'=1-p$ and $A_1A_2/A'=h$.
Applying~\eqref{eq:centre} to both inputs of~\eqref{eq:root} yields
\begin{align}
 E(r_1+r_2)F'/A'&=1+t x-Lx^2/2,\label{eq:interF}\\
 E(r_1+r_2)G'/X'&=1+w x-(\ell_1+z_2)x^2/2.\label{eq:interG}
\end{align}
Since each $E(r_i)F_i/A_i$ has zero linear coefficient, the
empty root pair contributes $hx$ in~\eqref{eq:interF} and
$\rho_2 x$ in~\eqref{eq:interG}. Reading the linear terms gives
$r'=r_1+r_2+t$ and $u'=r_1+r_2+w$.
Multiplying~\eqref{eq:interF} and~\eqref{eq:interG} by $E(t)$
gives~\eqref{eq:centre} for the new record. In particular,
the quadratic coefficient of $E(r')G'/X'$ is
$-(\ell_1+z_2+2tw-t^2)/2$. Substitution of $w=t+d'$ gives both
forms of $z'$. The expressions for $r'$ and $d'$ in terms of $Q$
and $M$ follow from $d_i=u_i-r_i$ and $h=p\rho_1=(1-p)\rho_2$.
\end{proof}

\section{Excluding smaller trees}\label{sec:check}
Fix $2\le m\le32$ and $c=\lfloor m/2\rfloor$.
By~\eqref{eq:sign} and Lemma~\ref{lem:root}, it suffices to prove
$(r')^2+t^2+L>0$ for all inputs in
$\cF_{j,c}\times\cF_{m-1-j,c}$ for each $j$ in~\eqref{eq:centroid}.
We bound the three terms over each such product.
If the resulting lower bound is inconclusive, we subdivide the product.

\subsection{Bounds for a family of records}\label{sec:bounds}
We enclose the coordinates of all records in a family in a single
box. Only $\rho$ and $d$ need both endpoints. In particular, the
coefficients of $\ell_i,z_i$ in Lemma~\ref{lem:root} are nonnegative,
so lower bounds for these four quantities suffice.
\begin{definition}\label{def:box}
A box consists of two closed intervals $I,D$ and four numbers
$r_-,u_-,\ell_-,z_-$. It covers a record if
\[
 \rho\in I,\qquad d\in D,\qquad r\ge r_-,\quad u\ge u_-,
 \quad\ell\ge\ell_-,\quad z\ge z_- .
\]
We require $\min I\ge1$ and $r_-,u_-\ge0$.
\end{definition}
The empty forest has $I=\{1\}$, $D=\{0\}$ and four zero bounds.
For a union of families take the interval hull in each of the
first two coordinates and the smaller of the two lower bounds
in each remaining coordinate.

All bounds lie in $2^{-22}\mathbb Z$. Write $\dn{v}$ and $\up{v}$
for rounding down and up to this grid. Thus $\dn{v}=2^{-22}
\lfloor 2^{22}v\rfloor$ and $\up{v}=-\dn{-v}$. For an interval $J$
write $[J]_*=[\dn{\min J},\up{\max J}]$ and
\[
 s(J)=\dn{\min_{v\in J}v^2},\qquad
 S(J)=\up{\max_{v\in J}v^2}.
\]
The minimum square is zero if $0\in J$. Otherwise it is the
smaller endpoint square. We use ordinary interval sums, differences,
products and quotients, with positive denominators. For example,
$\max(JK)$ is the largest of the four endpoint products.

Let $I_1,I_2$ enclose the two ratios $\rho_1,\rho_2$ in
\eqref{eq:mean}. For both $M(f,g)$ and $Q(f,g)=h+M(f,g)$
we round only after evaluating the entire quotient. For $P=M$ or $P=Q$ and intervals
$J,K$, let $P_-(J,K)$ be the minimum of $P(\min J,\min K)$ over
the four corners of $I_1\times I_2$, rounded down. Define $P_+(J,K)$
by using the maxima of $J,K$, taking the maximum over the corners
and rounding up. For a lower bound on $f$ or $g$ alone we insert that bound
as a singleton interval when computing $P_-$.
\begin{lemma}\label{lem:corners}
For $\rho_i\in I_i$, $f\in J$ and $g\in K$,
\[
 P_-(J,K)\le P(f,g)\le P_+(J,K)
 \qquad(P=M,Q).
\]
\end{lemma}
\begin{proof}
Both functions are increasing in $f$ and $g$. With $f,g$ fixed,
the functions are
\[
 \frac{\rho_2 f+\rho_1g}{\rho_1+\rho_2},
 \qquad
 \frac{\rho_1\rho_2+\rho_2 f+\rho_1g}{\rho_1+\rho_2}.
\]
Fixing either ratio makes each expression a quotient of affine
functions of the other ratio, with positive denominator. Its
derivative has constant sign or vanishes identically. Taking
endpoints in one variable and then the other gives both extrema.
\end{proof}

Subscripts $1,2$ denote input boxes, so $r_{1,-}$, for
example, bounds $r_1$ from below. For a disjoint union
\eqref{eq:join}, use
\begin{equation}\label{eq:boxjoin}
 I=[I_1 I_2]_*,\qquad D=D_1+D_2,\qquad
 z_-=z_{1,-}+z_{2,-}+\dn{-2\max(D_1D_2)}
\end{equation}
and add the lower bounds for $r,u,\ell$ separately.

At a new root we enclose $t=Q(d_1,d_2)$ in an interval $J$ and
bound $r'$ and $\ell'$ from below. Put
\begin{align}
 J&=[Q_-(D_1,D_2),Q_+(D_1,D_2)],\label{eq:JK}\\
 r'_-&=Q_-(u_{1,-}+r_{2,-},r_{1,-}+u_{2,-}),\label{eq:lowr}\\
 \ell'_-&=s(J)+M_-(z_{1,-}+\ell_{2,-},\ell_{1,-}+z_{2,-}).
 \label{eq:lowl}
\end{align}
The test at the centroid uses only $r'_-$ and $\ell'_-$.
To use the new branch as a component later, enclose $w=d_2+\rho_2$
in $K=D_2+I_2$ and compute
\begin{align}
 I'&=[1+I_2/I_1]_*,\qquad
 u'_-=r_{1,-}+u_{2,-}+\min I_2,\label{eq:boxa}\\
 D'&=(K-J)\cap[M_-(K-D_1,0),M_+(K-D_1,0)],\label{eq:boxd}\\
 z'_-&=\ell_{1,-}+z_{2,-}
    +\max\{s(J)+\dn{2\min(JD')},\,s(K)-S(D')\}.\label{eq:boxz}
\end{align}

\begin{lemma}\label{lem:propagate}
Suppose each of two boxes covers every record in its respective nonempty
family. For any choice of one record from each family,
\eqref{eq:boxjoin} with the three sums gives a box covering their
disjoint union, and~\eqref{eq:JK}--\eqref{eq:boxz} give a box
covering the new branch. In particular, if
\begin{equation}\label{eq:pass}
 \dn{(r'_-)^2}+\ell'_->0 ,
\end{equation}
then $(B')^2>A'C'$ for all the resulting branches.
\end{lemma}
\begin{proof}
For the union, the only signed product occurs in~\eqref{eq:joinz}.
Since $d_1d_2\le\max(D_1D_2)$, multiplication by $-2$ gives the
lower bound in~\eqref{eq:boxjoin}.

For the new root, Lemma~\ref{lem:corners} gives $t\in J$ and
$w\in K$ follows by addition. The positive weights in~\eqref{eq:full}
allow us to replace $r_i,u_i,\ell_i,z_i$ by their lower bounds
before minimizing. Thus $0\le r'_-\le r'$ and $\ell'_-\le\ell'$.
The bounds in~\eqref{eq:boxa} follow from~\eqref{eq:restricted}.
Both intervals in~\eqref{eq:boxd} contain $d'$ by~\eqref{eq:diff}.
In particular their intersection is nonempty. The two expressions
for $z'$ in Lemma~\ref{lem:root} give the two lower bounds
in~\eqref{eq:boxz}, so we may take the larger one. Finally
$\dn{(r'_-)^2}\le(r')^2$, and~\eqref{eq:sign} gives the conclusion.
\end{proof}

\subsection{Subdividing a product of two families}\label{sec:split}
Taking a hull may put the smallest value of $r$ from one record
together with the smallest value of $\ell$ from another. To recover
a sharper bound when needed, we keep the operations that produced
each box.

Each expression denotes a nonempty family of records. A leaf
denotes $\{(1,1)\}$, the singleton containing the record of the
empty forest. The internal operations are union of families,
disjoint union of forests, and addition of a root pair. The last two
operations act on all input combinations. Store at each node
the box computed from its children. A union node can be split
into its two children. If an input to a binary operation $P$
splits into $U_1,U_2$, use
\begin{equation}\label{eq:split}
 P(U_1\cup U_2,V)=P(U_1,V)\cup P(U_2,V)
 \qquad(P=\join,\rt)
\end{equation}
or the corresponding identity in the second input. This splits
the enclosing expression in two, with new boxes computed along
the path from the split to the top.

For two expressions $U,V$ let $\operatorname{Check}(U,V,b)$ be
the following test, where $b$ bounds the number of successive
splits on a path. Apply~\eqref{eq:pass} to the boxes at the tops of $U,V$.
\begin{enumerate}
\item If~\eqref{eq:pass} holds, return true.
\item Otherwise return false if $b=0$. Choose one input to split.
If the chosen split cannot be made, return false.
\item If $U$ splits into $U_1,U_2$, return true exactly when
$\operatorname{Check}(U_i,V,b-1)$ is true for both $i=1,2$.
For a split of $V$ use both children in the second argument.
\end{enumerate}
A true result proves $(B')^2>A'C'$ for every combination of the
two inputs. For a tree with $m\ge2$ pairs this is the strict inequality
at index $m-1$. Indeed, Lemma~\ref{lem:propagate} proves the bound at
a successful test of~\eqref{eq:pass}. At a split it follows by
induction on $b$ from~\eqref{eq:split} and the two recursive tests.
This implication holds for any grouping and split choices.
Whether the test succeeds within the budget can depend on both.

\subsection{The finite calculation}\label{sec:finite}
For each entry of~\eqref{eq:branches} and~\eqref{eq:forests},
the computation stores a list of expressions. The union of the
families they denote must contain every record in that entry.
An empty list represents an empty family, as for
$\cF_{n,0}$ with $n>0$. Such a list contributes no products.
For nonempty lists one may either take each pair of list
entries separately or first combine each list into a single union
expression. The latter choice saves space for large forests.
The containment follows by induction in table order. The initial
record is exact, each operation takes the full product of its
inputs, and replacing a list by its union drops no record.
For each $j$ in~\eqref{eq:centroid} we combine the list for
$\cF_{j,c}$ into one union expression $U_j$ and the list for
$\cF_{m-1-j,c}$ into another, $V_j$.
\begin{proposition}\label{prop:finite}
For each $2\le m\le32$, put $c=\lfloor m/2\rfloor$.
With the grouping and split choices of the accompanying program
\textup{\texttt{Pack.parVerify 3 32}}, the call
$\operatorname{Check}(U_j,V_j,256)$ returns true for every
$0\le j\le\lfloor(m-1)/2\rfloor$.
\end{proposition}
\begin{proof}[Computer-assisted proof]
Starting at the empty forest, we evaluated~\eqref{eq:branches}
and~\eqref{eq:forests} in the order specified after
Lemma~\ref{lem:enum}. We outline the grouping heuristics here.
For a disjoint union of total size greater than 15 the program
combines each input list before forming the product. For entries
of size at most 15 it groups boxes using the product of the endpoints of
$I$, the signed midpoint of $D$ and a separate test for
$\max D>\max\{15,2\min I\}$. It builds a binary tree of
unions within each group. Before grouping newly formed branches,
it subdivides expressions with low bounds for $\ell$ or $z$ or
with a large upper endpoint of $D$ and wide intervals, to a
depth of at most eight. Each split retains both children.
The functions \texttt{key} and \texttt{refine} in \texttt{Run.lean}
specify the grouping and the thresholds. The rule for choosing
which input to split during the test is in \texttt{Split.lean}.
Floating-point operations guide these choices. All endpoints and
the test~\eqref{eq:pass} use arbitrary-precision integers in units
of $2^{-22}$.

For each $m$ we took the conjunction over all $j$ in
\eqref{eq:centroid}, and then over all $m$. Grouping the terms of
this conjunction by $m$ gives the following counts.
\begin{center}
\begin{tabular}{crrrr}
\hline
$m$ & $2$--$8$ & $9$--$16$ & $17$--$24$ & $25$--$32$\\
\hline
Pairs of forest sizes tested & $19$ & $52$ & $84$ & $116$\\
Returning true & $19$ & $52$ & $84$ & $116$\\
\hline
\end{tabular}
\end{center}
There are $\sum_{m=2}^{32}\lceil m/2\rceil=271$ tests. The conjunction
\texttt{Pack.parVerify 3 32} evaluates to true.
Its first argument controls the grouping. The formal proof that
parallel evaluation gives the same conjunction as serial evaluation
is \texttt{Pack.parVerify\_eq}.
\end{proof}

\begin{proof}[Proof of Theorem~\ref{thm:main}]
Let $T$ have $2\le m\le32$ pairs. By Lemma~\ref{lem:enum},
$\Phi_T\bmod x^3$ is the first polynomial of a record
in~\eqref{eq:centroid}. Its two input records therefore belong
to the families denoted by $U_j,V_j$ for some $j$. At each union
of families the hull covers both families. Lemma~\ref{lem:propagate}
gives coverage for disjoint unions and for adding a root pair.
Proposition~\ref{prop:finite} and the induction in
Section~\ref{sec:split} now give $B^2>AC$ for the coefficients
of $\Phi_T\bmod x^3$. By~\eqref{eq:holes} this says
$a_{m-1}^2>a_{m-2}a_m$. Every tree with a perfect matching has
even order. The tree $T_*$ and~\eqref{eq:failure} therefore attain
the least possible order, $66$.
\end{proof}

\paragraph{Formal verification.}
The ancillary files contain the Lean~4.34.0 sources and a build
script. The formal argument starts with a finite vertex set,
adjacency and a matching involution. It proves that the recursive
representation preserves independent-set counts and that the table
includes the record of every required forest. In \texttt{Pair66},
\texttt{strictThrough64} gives the lower bound and
\texttt{globalMinimum66} combines it with the example.
The single use of \texttt{native\_decide} in \texttt{Finite.lean}
certifies the Boolean calculation in Proposition~\ref{prop:finite}.
It introduces a computation-specific axiom and relies on the Lean
compiler and runtime~\cite{Lean}.
The construction on 66 vertices is checked without native
evaluation. To repeat the verification, run \texttt{python verify.py}
in the ancillary directory with the Lean toolchain on the search path.

\end{document}